\documentclass[12pt]{article}
\usepackage{amsmath,amssymb}
\usepackage{longtable}
\usepackage[margin=25mm]{geometry}
\usepackage{here}
\usepackage{xcolor}
\usepackage{amsmath}
\usepackage{comment}
\usepackage{amssymb}
\usepackage{amsfonts}
\usepackage{theorem}
\usepackage{blkarray}
\usepackage{arydshln}
\usepackage{multirow}

\newcommand{\bigzerou}{%
\smash{\lower1.7ex\hbox{\bg 0}}}
\newtheorem{prop}{Proposition}
\newtheorem{defi}{Definition}

\newtheorem{conj}{Conjecture}

\newtheorem{Rem}{Remark}

\newcommand{\ba}{\begin{eqnarray}}
\newcommand{\ea}{\end{eqnarray}}
\newcommand{\ban}{\begin{eqnarray*}}
\newcommand{\ean}{\end{eqnarray*}}
\newcommand{\no}{\nonumber}

\newcommand{\mapright}[1]{%
\smash{\mathop{%
\hbox to 1.0cm{\rightarrowfill}}\limits^{#1}}}
\newcommand{\mapleft}[1]{%
\smash{\mathop{%
\hbox to 1.3cm{\leftarrowfill}}\limits^{#1}}}
\begin{document}

\title{
{\bf Analysis of Diagonal Anomaly and Heuristic Construction of 
 Genus $2$ Degree $1$ Virtual Structure Constants of Projective Hypersurfaces}
\author{Masao Jinzenji${}^{(1)}$, Ken Kuwata${}^{(2)}$ \\
\\
${}^{(1)}$\it Department of Mathematics, Okayama University \\
\it  Okayama, 700-8530, Japan\\
${}^{(2)}$\it Department of General Education \\
\it National Institute of Technology, Kagawa College \\
\it Chokushi, Takamatsu, 761-8058, Japan\\
\\
\it e-mail address: \it\hspace{0.3cm}${}^{(1)}$ pcj70e4e@okayama-u.ac.jp \\
\it\hspace{4.0cm}${}^{(2)}$ kuwata-k@t.kagawa-nct.ac.jp
}}
\maketitle
\begin{abstract}
In this paper, we explain the background idea of how to find the elliptic virtual 
structure constants in the degree $1$ case. Then we test whether this idea is 
applicable to the construction of $g=2, d=1$ virtual structure constants of projective hypersurfaces. 
As a result, we present the residue integral representation of the $g=2, d=1$
virtual structure constants, which are equal to the Gromov-Witten invariants in this case, of projective hypersurfaces. 
\end{abstract}

\section{Introduction}
Let $M_{N}^{k}$ be the non-singular degree $k$ hypersurface in $CP^{N-1}$. Let $\langle\prod_{a=0}^{N-2}({\cal O}_{h^{a}})^{m_{a}}\rangle_{g,d}$
be the genus $g$ and degree $d$ Gromov-Witten invariant of $M_{N}^{k}$, where $h$ is the pull-back of the hyperplane class of $CP^{N-1}$ 
by the inclusion $\iota: M_{N}^{k}\hookrightarrow CP^{N-1}$. We introduce here the topological selection rule of the Gromov-Witten invariant.
\ba
\langle\prod_{a=0}^{N-2}({\cal O}_{h^{a}})^{m_{a}}\rangle_{g,d}\neq 0 \Longrightarrow \sum_{a=0}^{N-2}m_{a}(a-1)=(N-5)(1-g)+(N-k)d.
\ea
In the $g=2,\;d=1$ case, we have
\ba
\langle\prod_{a=0}^{N-2}({\cal O}_{h^{a}})^{m_{a}}\rangle_{2,1}\neq 0 \Longrightarrow \sum_{a=0}^{N-2}m_{a}(a-1)=(N-5)(-1)+(N-k)=5-k.
\label{sel}
\ea
At this stage, we introduce the notation used in this paper.
\begin{defi}
\ban
e(z,w)&:=&\prod_{j=0}^{k}((k-j)z+jw),\\
w_{a}(z,w)&:=&\frac{z^{a}-w^{a}}{z-w}=\sum_{j=0}^{a-1}z^{j}w^{a-1-j},\\
\sum_{j=0}^{\infty}c_{j}(z)t^{j}&:=&\frac{(1+(z)t)^{N}}{(1+(kz)t)}.
\ean
\end{defi}
\begin{Rem}
In this paper, $\frac{1}{2\pi\sqrt{-1}}\oint_{C_{(\lambda)}} dz_{i}$ means taking the residue of the integrand at $z_{i}=\lambda$. We use iterated operation of residue integral $\frac{1}{2\pi\sqrt{-1}}\oint_{C_{(\lambda)}} dz_{i}$, and we fix the order of integration in {\bf the ascending order of subscript $i$}. In other words, we first take the residue with respect to $z_1$, and then with respect to $z_2$.
\end{Rem}
In \cite{JK}, we proposed the following conjecture for the $g=1,d=1$ Gromov-Witten invariant of $M_{N}^{k}$. Of course, our conjecture was the formula of the elliptic virtual structure constants, but after the mirror 
transformation, our conjecture becomes equivalent to the formula below.
\begin{conj}
Let $\langle\prod_{a=2}^{N-2}({\cal O}_{h^{a}})^{m_{a}}\rangle_{1,1}$ be the genus $1$ and degree $1$
Gromov-Witten invariant of $M_{N}^{k}$. Then the following equality holds.
\ban
&&\langle\prod_{a=2}^{N-2}({\cal O}_{h^{a}})^{m_{a}}\rangle_{1,1}=\\
&&-\frac{1}{24}\left(\frac{1}{2\pi\sqrt{-1}}\right)^2\oint_{C_{(0)}}dz_{1}\oint_{C_{(0)}}dz_{2}
\biggl{(}\frac{c_{N-2}(z_{1})}{(z_{1}-z_{2})}-c_{N-3}(z_{1})\biggr)e(z_{1},z_{2})\prod_{a=2}^{N-2}\left(w_{a}(z_{1},z_{2})\right)^{m_a}\frac{1}{(z_{1})^{N}}
\frac{1}{(z_{2})^{N}}\\
&&+\frac{1}{24}\left(\frac{1}{2}(N-1)-(N-\frac{1}{k})\right)k^{k}\left(\prod_{a=2}^{N-2}a^{m_{a}}\right).
\label{g1Nk}
\ean
\label{g=1}
\end{conj}
In this paper, we briefly explain how we reached the above conjecture in Subsection 2.1. In Subsection 2.2, we try to 
extend the above formula to the $g=2,d=1$ Gromov-Witten invariant of $M_{N}^{k}$. Our main result 
of this paper is the following. 
\begin{conj}
Let $\langle\prod_{a=2}^{N-2}({\cal O}_{h^{a}})^{m_{a}}\rangle_{2,1}$ be the genus $2$ and degree $1$
Gromov-Witten invariant of $M_{N}^{k}$. Then the following equality holds.
\ban
&&\langle\prod_{a=2}^{N-2}({\cal O}_{h^{a}})^{m_{a}}\rangle_{2,1}=\\
&&-\left(\frac{1}{2\pi\sqrt{-1}}\right)^2\oint_{C_{(0)}}dz_{1}\oint_{C_{(0)}}dz_{2}
\biggl{(}\frac{1}{1152}\frac{c_{N-2}(z_{1})^2}{(z_{1}-z_{2})^4}-\frac{1}{480}\frac{c_{N-2}(z_{1})c_{N-3}(z_{1})}{(z_{1}-z_{2})^3}+\frac{7}{5760}\frac{c_{N-3}(z_{1})^2}{(z_{1}-z_{2})^2}\\
&&-\frac{1}{2880}\frac{c_{N-3}(z_{1})c_{N-4}(z_{1})-c_{N-2}(z_{1})c_{N-5}(z_{1})}{(z_{1}-z_{2})}\biggr{)}
e(z_{1},z_{2})\prod_{a=2}^{N-2}\left(w_{a}(z_{1},z_{2})\right)^{m_a}\frac{1}{(z_{1})^{N}}
\frac{1}{(z_{2})^{N}}
\ean
\ban
&&-\frac{1}{1152}\left(\frac{1}{2\pi\sqrt{-1}}\right)^2\oint_{C_{(0)}}dz_{1}\oint_{C_{(0)}}dz_{2}
\biggl{(}\frac{c_{N-2}(z_{1})}{(z_{1}-z_{2})}-c_{N-3}(z_{1})\biggr)\biggl{(}\frac{c_{N-2}(z_{2})}{(z_{2}-z_{1})}-c_{N-3}(z_{2})\biggr)\\
&&\times \frac{1}{(z_{1}-z_{2})^2}e(z_{1},z_{2})\prod_{a=2}^{N-2}\left(w_{a}(z_{1},z_{2})\right)^{m_a}\frac{1}{(z_{1})^{N}}
\frac{1}{(z_{2})^{N}}
\ean
\ban
&&+\frac{1}{5760}\biggl(A^{N,k,1}\left(\frac{1}{2\pi\sqrt{-1}}\right)^2
\oint_{C_{(0)}}dz_{2}\oint_{C_{(z_{2})}}dz_{1}\frac{e(z_{1},z_{2})}{k(z_{1}-z_{2})(z_{2})^{7}}\prod_{a=2}^{N-2}\left(w_{a}(z_{1},z_{2})\right)^{m_a}\\
&&+B^{N,k,1}\left(\frac{1}{2\pi\sqrt{-1}}\right)^2
\oint_{C_{(0)}}dz_{2}\oint_{C_{(z_{2})}}dz_{1}\frac{e(z_{1},z_{2})(2z_{1}-z_{2})}{k(z_{1}-z_{2})^3(z_{1})^3(z_{2})^{3}}\prod_{a=2}^{N-2}\left(w_{a}(z_{1},z_{2})\right)^{m_a}\biggr),
\label{ku0}
\ean
where $A^{N,k,1}$ and $B^{N,k,1}$ are given by,
\ban
A^{N,k,1}&=&\frac{1}{k^5}\biggl(5(k-1)^{2N}+(-1)^N(2k^2-44k+74)(k-1)^N+\frac{5}{24}k^4\cdot N^5+(-\frac{41}{24}k^4-\frac{3}{4}k^3)N^4\\
&&+(\frac{27}{8}k^4+\frac{43}{6}k^3+\frac{1}{2}k^2)N^3+(-\frac{101}{24}k^4+\frac{91}{12}k^3-\frac{85}{12}k^2-\frac{539}{6}k+70)N^2\\
&&+(\frac{7}{6}k^4+\frac{13}{3}k^3-\frac{501}{4}k^2+\frac{707}{2}k-210)N+
\frac{7}{6}k^4-\frac{49}{3}k^3+
\frac{485}{6}k^2-\frac{407}{3}k+61\biggr),\\
&&\\
B^{N,k,1}&=&\frac{5}{2}\frac{1}{k^2}N(N-1)((k-1)^2-(-1)^N(k-1)^N)+\delta_{k,1}(N-1)(N-2)\\
&&+\delta_{k,2}(\frac{3}{4}(N-1)^2-\frac{3}{8}-\frac{3}{8}(-1)^N).
\ean
\label{g=2}
\end{conj}

\begin{Rem}
The degree $0$ term of the generating function of genus $2$ Gromov-Witten invariants is constant.
Therefore, the degree $1$ part is invariant under the mirror transformation, and the expected $g=2, d=1$ virtual structure constants are the same as the corresponding Gromov-Witten invariants.
\end{Rem}

Evaluation of genus 2 Gromov-Witten invariants is quite a hard problem. In the nineties, approaches from 
holomorphic anomaly \cite{BCOV2} for Calabi-Yau 3-folds, Virasoro Conjecture for lower dimensional 
projective spaces \cite{EHX,EJX,EX} and localization computation for projective spaces \cite{GP2,KZ} appeared. These works were used as sources of numerical data in the early stage of our study in 
this direction. Moreover, our construction arose from the explicit results obtained from \cite{GP,GP2}.
Recently, the result obtained from chasing the process of degeneration of higher-genus curves to nodal curves (which we regard as a modern version of the work by Caporaso and Harris \cite{CH}) gives us all the 
Gromov-Witten invariants of all genera and degrees for projective hypersurfaces \cite{ABPZ}.
But the method used in \cite{ABPZ} seems quite complicated for human computation. In this paper, we 
used the numerical data evaluated by AI Claude\footnote{See the
footnote on the tables for the method.}. In this sense, it is better to say that our aim in this paper is to search for a shortcut of computation from the point of view of mirror symmetry, or virtual structure constants.

\section*{Acknowledgment}  We would like to thank Prof. H. Suzuki for valuable discussions.  We have to note that assistance of the AI Claude was crucial for our purpose of this paper. Our research is partially supported by JSPS grants No. 22K03289 and No. 24H00182.

\section{Analysis of Diagonal Anomaly}
\subsection{What is Diagonal Anomaly?}
Let us start with localization computation of the $g=0,d=1$ Gromov-Witten invariant of the quintic 3-fold 
$M_{5}^{5}$ \cite{kont}:
\ba
2875=\langle*\rangle_{0,1}=-\frac{1}{2}\sum_{i\neq j}\frac{(\lambda_{i}-\lambda_{j})^2\prod_{r=0}^{5}((5-r)\lambda_{i}+r\lambda_{j})}{\prod_{l\neq i}(\lambda_{i}-\lambda_{l})\prod_{m\neq j}(\lambda_{j}-\lambda_{m})}  .
\label{to1}
\ea
In the above formula, $\lambda_{i}\;(i=1,2,3,4,5)$ is the character of the torus action on $CP^{4}$:
\ban
(e^{\lambda_{1}t}X_{1}:e^{\lambda_{2}t}X_{2}:e^{\lambda_{3}t}X_{3}:e^{\lambda_{4}t}X_{4}:
e^{\lambda_{5}t}X_{5}).
\ean
We can express the summand in (\ref{to1}) as the following residue integral:
\ba
R_{0}(i,j):=\left(\frac{1}{2\pi\sqrt{-1}}\right)^2\oint_{C_{(\lambda_{i})}}dz_{1}
\oint_{C_{(\lambda_{j})}}dz_{2}\frac{(z_{1}-z_{2})^2 e(z_{1},z_{2})}{\prod_{m=1}^{5}(z_{1}-\lambda_{m})\prod_{l=1}^{5}(z_{2}-\lambda_{l})},
\ea
where $\frac{1}{2\pi\sqrt{-1}}\oint_{C_{(\lambda_{i})}}dz$ denotes the operation of taking the residue 
at $z=\lambda_{i}$. In this case, we can easily see that $R_{0}(i,i)$ vanishes, which means the residue 
integral is free from diagonal anomaly. Hence, we can obtain 
\ban
2875=-\frac{1}{2}\sum_{i=1}^{5}\sum_{j=1}^{5}\left(\frac{1}{2\pi\sqrt{-1}}\right)^2\oint_{C_{(\lambda_{i})}}dz_{1}
\oint_{C_{(\lambda_{j})}}dz_{2}\frac{(z_{1}-z_{2})^2 e(z_{1},z_{2})}{\prod_{m=1}^{5}(z_{1}-\lambda_{m})\prod_{l=1}^{5}(z_{2}-\lambda_{l})}.
\ean 
The above expression tells us that we take all the residues of the integrand with respect to both $z_{1}$ 
and $z_{2}$. Hence we can take the limit $\lambda_{i}\rightarrow 0$ and obtain 
\ba
2875=-\frac{1}{2}\left(\frac{1}{2\pi\sqrt{-1}}\right)^2\oint_{C_{(0)}}dz_{1}
\oint_{C_{(0)}}dz_{2}\frac{(z_{1}-z_{2})^2 e(z_{1},z_{2})}{(z_{1})^{5}(z_{2})^{5}},
\ea
where $\frac{1}{2\pi\sqrt{-1}}\oint_{C_{(0)}}dz$ means the operation of taking the residue at $z=0$.
This is the essence of the discussion done in \cite{Jin6}. 

Next, we discuss the $g=1$ case. We take Gromov-Witten invariant $\langle\left({\cal O}_{h^{2}}\right)^3\rangle_{1,1}$ of $CP^{2}$ as an example. According to the literature \cite{GP, GP2}, localization computation of the invariant is given as follows.
\ba
0&=&\langle\left({\cal O}_{h^{2}}\right)^3\rangle_{1,1}=\sum_{i\neq j}R_{1}(i,j),\no\\
&&\no\\
R_{1}(i,j)&:=&-\frac{1}{24}\left(\frac{1}{2\pi\sqrt{-1}}\right)^2\oint_{C_{(\lambda_{i})}}dz_{1}
\oint_{C_{(\lambda_{j})}}dz_{2}\left(\frac{c_{2}(z_{1};\lambda_{*})}{z_{1}-z_{2}}-c_{1}(z_{1};\lambda_{*})\right)\left(w_{2}(z_{1},z_{2})\right)^3\no\\
&&\times\frac{1}{\prod_{m=1}^{3}(z_{1}-\lambda_{m})\prod_{l=1}^{3}(z_{2}-\lambda_{l})},
\ea
where $c_{i}(z;\lambda_{*})$ is the equivariant Chern class of $CP^{2}$:
\ban
1+tc_{1}(z;\lambda_{*})+t^2c_{2}(z;\lambda_{*})+t^{3}c_{3}(z;\lambda_{*})
:=(1+t(z-\lambda_{1}))(1+t(z-\lambda_{2}))(1+t(z-\lambda_{3})).
\ean
In this case, we can see that
\ban
\sum_{i=1}^{3}\sum_{j=1}^{3}R_{1}(i,j)=\frac{1}{2}.
\ean
Hence after taking the non-equivariant limit $\lambda_{i}\rightarrow 0\;\;(i=1,2,3)$, we obtain
\ba
-\frac{1}{24}\left(\frac{1}{2\pi\sqrt{-1}}\right)^2\oint_{C_{(0)}}dz_{1}
\oint_{C_{(0)}}dz_{2}\left(\frac{c_{2}(z_{1})}{z_{1}-z_{2}}-c_{1}(z_{1})\right)\left(w_{2}(z_{1},z_{2})\right)^3\frac{1}{(z_{1})^3(z_{2})^3}=\frac{1}{2},
\label{noeq}
\ea
where $c_{i}(z)$ is given by
\ban
1+tc_{1}(z)+t^2c_{2}(z)+t^3c_{3}(z)=(1+tz)^3.
\ean
Then we can also see 
\ba
\sum_{i=1}^{3}R_{1}(i,i)=\frac{1}{2}.
\label{holano1}
\ea
This is the diagonal anomaly. Then {\bf our first strategy is to compute Gromov-Witten invariants by subtracting this diagonal anomaly from the residue integral of the type given in 
(\ref{noeq})}.

With this strategy, we tried to express (\ref{holano1}) in terms of a residue integral. Through trial and error, 
we obtained the following expression:
\ba
\frac{1}{2}=\frac{1}{24}\cdot\frac{3}{2}\cdot\frac{1}{2\pi\sqrt{-1}}\oint_{C_{(0)}}dz_{1}\frac{w_{2}(z_{1},z_{1})^3}{(z_{1})^4}. 
\label{holano2}
\ea  

Our second strategy is the following.\\
{\bf In order to evaluate the genus $1$ Gromov-Witten invariants of $M_{N}^{k}$, we insert $e(z_{1},z_{2})$ to the integrand of (\ref{noeq}), replace the Chern classes by the ones of 
the hypersurface $M_{N}^{k}$ and subtract the diagonal anomaly obtained from generalization of 
(\ref{holano2}) from the resulting residue integral.}
\\
Using this, we assumed the following expression of $\langle\prod_{a=2}^{N-2}({\cal O}_{h^{a}})^{m_{a}}\rangle_{1,1}$ of $M_{N}^{k}$.
\ban
&&\langle\prod_{a=2}^{N-2}({\cal O}_{h^{a}})^{m_{a}}\rangle_{1,1}\\
&=&-\frac{1}{24}\left(\frac{1}{2\pi\sqrt{-1}}\right)^2\oint_{C_{(0)}}dz_{1}
\oint_{C_{(0)}}dz_{2}\left(\frac{c_{N-2}(z_{1})}{z_{1}-z_{2}}-c_{N-3}(z_{1})\right)e(z_{1},z_{2})\prod_{a=2}^{N-2}w_{a}(z_{1},z_{2})^{m_{a}}\frac{1}{(z_{1})^N(z_{2})^N}\\
&&+R_{1,1}^{N,k}(m_{2},\cdots,m_{N-2}),
\ean
where $c_{i}(z)$ is given by
\ba
\sum_{j=0}^{\infty}c_{j}(z)t^{j}&:=&\frac{(1+(z)t)^{N}}{(1+(kz)t)},
\label{chern}
\ea
and the term $R_{1,1}^{N,k}(m_{2},\cdots,m_{N-2})$ represents the effect of subtracting the diagonal anomaly. $R_{1,1}^{N,k}(m_{2},\cdots,m_{N-2})$ was determined by using the known data of $\langle\prod_{a=2}^{N-2}({\cal O}_{h^{a}})^{m_{a}}\rangle_{1,1}$ of $M_{N}^{k}$ computed from the BCOV formula \cite{BCOV},
the Virasoro conjecture \cite{EJX} and the degeneration formula \cite{P}. The result is
\ban
&&R^{N,k}_{1,1}(m_{2},\cdots,m_{N-2})\\
&=&\frac{1}{24}\left(\frac{1}{2}(N-1)-(N-\frac{1}{k})\right)\cdot\frac{1}{2\pi\sqrt{-1}}\oint_{C_{(0)}}\frac{e(z_{1},z_{1})\prod_{a=2}^{N-2}w_{a}(z_{1},z_{1})^{m_{a}}}{kz_{1}(z_{1})^{N+1}}\\
&=&\frac{1}{24}\left(\frac{1}{2}(N-1)-(N-\frac{1}{k})\right)k^{k}\left(\prod_{a=2}^{N-2}a^{m_{a}}\right).
\ean
This is the outline of how we reached Conjecture \ref{g=1} in \cite{JK}. In the next subsection, we test 
whether our strategy is applicable to the $g=2, d=1$ Gromov-Witten invariant $\langle\prod_{a=2}^{N-2}({\cal O}_{h^{a}})^{m_{a}}\rangle_{2,1}$ of $M_{N}^{k}$. 

\subsection{Analysis in the $g=2, d=1$ Case of $CP^{N-2}$}
According to \cite{GP,GP2}, $\langle\prod_{a=2}^{N-2}({\cal O}_{h^{a}})^{m_{a}}\rangle_{2,1}$
of $CP^{N-2}$
is evaluated by the following formula:
\ban
\langle\prod_{a=2}^{N-2}({\cal O}_{h^{a}})^{m_{a}}\rangle_{2,1}=\sum_{i\neq j}R_{2}^{a}(i,j)+\sum_{i\neq j}R_{2}^{b}(i,j),
\ean
where 
\ban
&&R_{2}^{a}(i,j)\\
&=&-\left(\frac{1}{2\pi\sqrt{-1}}\right)^2\oint_{C_{(\lambda_{i})}}dz_{1}\oint_{C_{(\lambda_{j})}}dz_{2}
\biggl{(}\frac{1}{1152}\frac{c_{N-2}(z_{1};\lambda_{*})^2}{(z_{1}-z_{2})^4}-\frac{1}{480}\frac{c_{N-2}(z_{1};\lambda_{*})c_{N-3}(z_{1};\lambda_{*})}{(z_{1}-z_{2})^3}\\
&&+\frac{7}{5760}\frac{c_{N-3}(z_{1};\lambda_{*})^2}{(z_{1}-z_{2})^2}-\frac{1}{2880}\frac{c_{N-3}(z_{1};\lambda_{*})c_{N-4}(z_{1};\lambda_{*})-c_{N-2}(z_{1};\lambda_{*})c_{N-5}(z_{1};\lambda_{*})}{(z_{1}-z_{2})}\biggr{)}\\
&&\times\prod_{a=2}^{N-2}\left(w_{a}(z_{1},z_{2})\right)^{m_a}
\frac{1}{\prod_{m=1}^{N-1}(z_{1}-\lambda_{m})\prod_{l=1}^{N-1}(z_{2}-\lambda_{l})},
\ean
and 
\ban
&&R_{2}^{b}(i,j)\\
&=&-\frac{1}{1152}\left(\frac{1}{2\pi\sqrt{-1}}\right)^2\oint_{C_{(\lambda_{i})}}dz_{1}\oint_{C_{(\lambda_{j})}}dz_{2}
\biggl{(}\frac{c_{N-2}(z_{1};\lambda_{*})}{(z_{1}-z_{2})}-c_{N-3}(z_{1};\lambda_{*})\biggr)\biggl{(}\frac{c_{N-2}(z_{2};\lambda_{*})}{(z_{2}-z_{1})}-c_{N-3}(z_{2};\lambda_{*})\biggr)\\
&&\times \frac{1}{(z_{1}-z_{2})^2}\prod_{a=2}^{N-2}\left(w_{a}(z_{1},z_{2})\right)^{m_a}
\frac{1}{\prod_{m=1}^{N-1}(z_{1}-\lambda_{m})\prod_{l=1}^{N-1}(z_{2}-\lambda_{l})},
\ean
where $c_{i}(z;\lambda_{*})$ is given by 
\ban
\sum_{i=0}^{N-1}t^{i}c_{i}(z;\lambda_{*})=\prod_{j=1}^{N-1}\left((1+t(z-\lambda_{j}))\right).
\ean

In this case, the diagonal anomaly is given by
\ba
da_{2}^{N}(m_{2},\cdots,m_{N-2}):=\sum_{i=1}^{N-1}\left(R_{2}^{a}(i,i)+R_{2}^{b}(i,i)\right).
\ea
As can be seen from (\ref{sel}), the non-trivial $g=2,d=1$ Gromov-Witten invariants we can compute
are 
\ba
\langle({\cal O}_{h^2})^4\rangle_{2,1},\;\;\;\langle({\cal O}_{h^2})^2{\cal O}_{h^{3}}\rangle_{2,1},\;\;\;\langle{\cal O}_{h^2}{\cal O}_{h^{4}}\rangle_{2,1},\;\;\;\langle({\cal O}_{h^3})^2\rangle_{2,1},\;\;\;\langle{\cal O}_{h^5}\rangle_{2,1}.
\label{5ex}
\ea
We computed the diagonal anomaly for these five cases up to at least $N=20$ and determined a 
concise expression of $da_{2}^{N}(m_{2},\cdots,m_{N-2})$. Then applying our first strategy, we 
reached the following conjecture.
\begin{conj}
Let $\langle\prod_{a=2}^{N-2}({\cal O}_{h^{a}})^{m_{a}}\rangle_{2,1}$ be the genus $2$ and degree $1$
Gromov-Witten invariant of $CP^{N-2}(=M_{N}^{1})$. Then the following equality holds.
\ban
&&\langle\prod_{a=2}^{N-2}({\cal O}_{h^{a}})^{m_{a}}\rangle_{2,1}=\\
&&-\left(\frac{1}{2\pi\sqrt{-1}}\right)^2\oint_{C_{(0)}}dz_{1}\oint_{C_{(0)}}dz_{2}
\biggl{(}\frac{1}{1152}\frac{c_{N-2}(z_{1})^2}{(z_{1}-z_{2})^4}-\frac{1}{480}\frac{c_{N-2}(z_{1})c_{N-3}(z_{1})}{(z_{1}-z_{2})^3}+\frac{7}{5760}\frac{c_{N-3}(z_{1})^2}{(z_{1}-z_{2})^2}\\
&&-\frac{1}{2880}\frac{c_{N-3}(z_{1})c_{N-4}(z_{1})-c_{N-2}(z_{1})c_{N-5}(z_{1})}{(z_{1}-z_{2})}\biggr{)}
z_{1}z_{2}\prod_{a=2}^{N-2}\left(w_{a}(z_{1},z_{2})\right)^{m_a}\frac{1}{(z_{1})^{N}}
\frac{1}{(z_{2})^{N}}
\ean
\ban
&&-\frac{1}{1152}\left(\frac{1}{2\pi\sqrt{-1}}\right)^2\oint_{C_{(0)}}dz_{1}\oint_{C_{(0)}}dz_{2}
\biggl{(}\frac{c_{N-2}(z_{1})}{(z_{1}-z_{2})}-c_{N-3}(z_{1})\biggr)\biggl{(}\frac{c_{N-2}(z_{2})}{(z_{2}-z_{1})}-c_{N-3}(z_{2})\biggr)\\
&&\times \frac{1}{(z_{1}-z_{2})^2}z_{1}z_{2}\prod_{a=2}^{N-2}\left(w_{a}(z_{1},z_{2})\right)^{m_a}\frac{1}{(z_{1})^{N}}
\frac{1}{(z_{2})^{N}}\\
&&+\frac{1}{5760}\left(\frac{1}{24}(N-1)(N-2)(N-3)(N-4)(5N-9)\left(\prod_{a=2}^{N-2}a^{m_{a}}\right)+(N-1)(N-2)\left(\sum_{a=2}^{N-2}m_{a}a\right)\right),
\label{g2N1}
\ean
where $c_{i}(z)$ is given by 
\ban
\sum_{i=0}^{N-1}t^{i}c_{i}(z)=(1+tz)^{N-1}.
\ean
\label{g=2,k=1}
\end{conj}

In this conjecture, the effect of subtracting the diagonal anomaly is expressed by the term:
\ban
R^{N,1}_{2,1}(m_{2},\cdots,m_{N-2})&:=&\frac{1}{5760}\Biggl(\frac{1}{24}(N-1)(N-2)(N-3)(N-4)(5N-9)\left(\prod_{a=2}^{N-2}a^{m_{a}}\right)\\
&&+(N-1)(N-2)\left(\sum_{a=2}^{N-2}m_{a}a\right)\Biggr).
\ean
$R^{N,1}_{2,1}(m_{2},\cdots,m_{N-2})$ can be rewritten as follows:
\ban
&&\\
&=&\frac{1}{5760}\left(\frac{1}{24}(N-1)(N-2)(N-3)(N-4)(5N-9)\left(\prod_{a=2}^{N-2}a^{m_{a}}\right)+(N-1)(N-2)\left(\sum_{a=2}^{N-2}m_{a}a\right)\right)\no\\
&=&\frac{1}{5760}\Biggl(\left(\frac{16}{24}(N-1)(N-2)(N-3)(N-4)+\frac{25}{120}(N-1)(N-2)(N-3)(N-4)(N-5)\right)\left(\prod_{a=2}^{N-2}a^{m_{a}}\right)\no\\
&&+(N-1)(N-2)\left(\sum_{a=2}^{N-2}m_{a}a\right)\Biggr)\no\\
&=&\frac{1}{5760}\Biggl(\left(16{}_{N-1}C_{4}+25{}_{N-1}C_{5}\right)\left(\prod_{a=2}^{N-2}a^{m_{a}}\right)+2{}_{N-1}C_{2}\left(\sum_{a=2}^{N-2}m_{a}a\right)\Biggr).
\label{5}
\ean
We then found the following residue integral representation of the term.
\begin{prop}
\ban
&&R^{N,1}_{2,1}(m_{2},\cdots,m_{N-2})\\&=&\frac{1}{5760}\biggl(\left(16{}_{N-1}C_{4}+25{}_{N-1}C_{5}\right)\left(\frac{1}{2\pi\sqrt{-1}}\right)^2
\oint_{C_{(0)}}dz_{2}\oint_{C_{(z_{2})}}dz_{1}\frac{z_{1}z_{2}}{(z_{1}-z_{2})(z_{2})^{7}}\\
&&\times\prod_{a=2}^{N-2}\left(w_{a}(z_{1},z_{2})\right)^{m_a}+2{}_{N-1}C_2\left(\frac{1}{2\pi\sqrt{-1}}\right)^2
\oint_{C_{(0)}}dz_{2}\oint_{C_{(z_{2})}}dz_{1}\frac{z_{1}z_{2}(2z_{1}-z_{2})}{(z_{1}-z_{2})^3(z_{1})^3(z_{2})^{3}}\\&&\times\prod_{a=2}^{N-2}\left(w_{a}(z_{1},z_{2})\right)^{m_a}\biggr).
\label{ku1}
\ean
\end{prop}
We can prove the Proposition by testing the formula in each of the five cases given in (\ref{5ex}).\footnote{This proposition is the contribution from the second author.} 

Then we apply our second strategy and assumed the following equality in the $M_{N}^{k}$ case:
\ban
&&\langle\prod_{a=2}^{N-2}({\cal O}_{h^{a}})^{m_{a}}\rangle_{2,1}=\\
&&-\left(\frac{1}{2\pi\sqrt{-1}}\right)^2\oint_{C_{(0)}}dz_{1}\oint_{C_{(0)}}dz_{2}
\biggl{(}\frac{1}{1152}\frac{c_{N-2}(z_{1})^2}{(z_{1}-z_{2})^4}-\frac{1}{480}\frac{c_{N-2}(z_{1})c_{N-3}(z_{1})}{(z_{1}-z_{2})^3}+\frac{7}{5760}\frac{c_{N-3}(z_{1})^2}{(z_{1}-z_{2})^2}\\
&&-\frac{1}{2880}\frac{c_{N-3}(z_{1})c_{N-4}(z_{1})-c_{N-2}(z_{1})c_{N-5}(z_{1})}{(z_{1}-z_{2})}\biggr{)}
e(z_{1},z_{2})\prod_{a=2}^{N-2}\left(w_{a}(z_{1},z_{2})\right)^{m_a}\frac{1}{(z_{1})^{N}}
\frac{1}{(z_{2})^{N}}
\ean
\ban
&&-\frac{1}{1152}\left(\frac{1}{2\pi\sqrt{-1}}\right)^2\oint_{C_{(0)}}dz_{1}\oint_{C_{(0)}}dz_{2}
\biggl{(}\frac{c_{N-2}(z_{1})}{(z_{1}-z_{2})}-c_{N-3}(z_{1})\biggr)\biggl{(}\frac{c_{N-2}(z_{2})}{(z_{2}-z_{1})}-c_{N-3}(z_{2})\biggr)\\
&&\times \frac{1}{(z_{1}-z_{2})^2}e(z_{1},z_{2})\prod_{a=2}^{N-2}\left(w_{a}(z_{1},z_{2})\right)^{m_a}\frac{1}{(z_{1})^{N}}
\frac{1}{(z_{2})^{N}}
\ean
\ban
&&+\frac{1}{5760}\biggl(A^{N,k,1}\left(\frac{1}{2\pi\sqrt{-1}}\right)^2
\oint_{C_{(0)}}dz_{2}\oint_{C_{(z_{2})}}dz_{1}\frac{e(z_{1},z_{2})}{k(z_{1}-z_{2})(z_{2})^{7}}\prod_{a=2}^{N-2}\left(w_{a}(z_{1},z_{2})\right)^{m_a}\\
&&+B^{N,k,1}\left(\frac{1}{2\pi\sqrt{-1}}\right)^2
\oint_{C_{(0)}}dz_{2}\oint_{C_{(z_{2})}}dz_{1}\frac{e(z_{1},z_{2})(2z_{1}-z_{2})}{k(z_{1}-z_{2})^3(z_{1})^3(z_{2})^{3}}\prod_{a=2}^{N-2}\left(w_{a}(z_{1},z_{2})\right)^{m_a}\biggr),
\label{ku2}
\ean
where $c_{i}(z)$ is given by (\ref{chern}).

In the $k=1$ case, we already have
\ban
A^{N,1,1}&=&16{}_{N-1}C_{4}+25{}_{N-1}C_{5},\\
\\
B^{N,1,1}&=&2{}_{N-1}C_{2}.
\ean
Then what remains is to determine $A^{N,k,1}$ and $B^{N,k,1}$ in the $k=2,3,4,5$ cases. 
In these cases, the non-trivial Gromov-Witten invariants are
\ba
k=2&&\;\;\;\langle({\cal O}_{h^2})^3\rangle_{2,1},\;\;\;\langle{\cal O}_{h^2}{\cal O}_{h^{3}}\rangle_{2,1},\;\;\;\langle{\cal O}_{h^4}\rangle_{2,1},\no\\
k=3&&\;\;\;\langle({\cal O}_{h^2})^2\rangle_{2,1},\;\;\;\langle{\cal O}_{h^{3}}\rangle_{2,1},\no\\
k=4&&\;\;\;\langle{\cal O}_{h^2}\rangle_{2,1},\no\\
k=5&&\;\;\;\langle{\cal O}_{h}\rangle_{2,1}=\langle*\rangle_{2,1}.
\ea
In order to go further, we need to have the data of these Gromov-Witten invariants for $N$ as large as
possible. Theoretically, we can use the literature \cite{ABPZ}, but we thought that the actual computational 
process is extremely complicated. Therefore, we used AI Claude to obtain numerical data for these invariants. Explicit data are given as follows\footnote{The numerical data were computed by the AI Claude (Anthropic) using a
localization argument over the Fano scheme of lines, in the spirit of the
degenerate contribution formula [14]. This computation is not based on [1],
and we do not claim a proof of the formula used.
For $k=2$ the data in Table~1 agree with torus localization on $M_N^2$ itself
for $N\le 30$. The case $k=1$ is covered by Conjecture~3, which is based on
the localization computation on $\mathbb{CP}^{N-2}$. For $k=3,4,5$ and $N\ge 6$
we have not checked the data independently.}. 

{\small\renewcommand{\arraystretch}{2.0}
\begin{longtable}{cccc}
\caption{$k=2$}\label{tab:k2} \\
\hline
$N$ & $\langle \mathcal{O}_{h^{4}}\rangle_{2,1}$ & $\langle \mathcal{O}_{h^{3}}\mathcal{O}_{h^{2}}\rangle_{2,1}$ & $\langle (\mathcal{O}_{h^{2}})^3\rangle_{2,1}$ \\
\hline\endfirsthead
\hline
$N$ & $\langle \mathcal{O}_{h^{4}}\rangle_{2,1}$ & $\langle \mathcal{O}_{h^{3}}\mathcal{O}_{h^{2}}\rangle_{2,1}$ & $\langle (\mathcal{O}_{h^{2}})^3\rangle_{2,1}$ \\
\hline\endhead
$3$ & $0$ & $0$ & $0$ \\
$4$ & $0$ & $0$ & $0$ \\
$5$ & $0$ & $\dfrac{1}{480}$ & $\dfrac{1}{240}$ \\
$6$ & $\dfrac{5}{288}$ & $\dfrac{29}{480}$ & $\dfrac{149}{1440}$ \\
$7$ & $\dfrac{11}{72}$ & $\dfrac{83}{240}$ & $\dfrac{97}{180}$ \\
$8$ & $\dfrac{25}{36}$ & $\dfrac{119}{90}$ & $\dfrac{39}{20}$ \\
$9$ & $\dfrac{71}{36}$ & $\dfrac{2521}{720}$ & $\dfrac{1811}{360}$ \\
$10$ & $\dfrac{1345}{288}$ & $\dfrac{2293}{288}$ & $\dfrac{3241}{288}$ \\
$11$ & $\dfrac{85}{9}$ & $\dfrac{4525}{288}$ & $\dfrac{1055}{48}$ \\
$12$ & $\dfrac{158}{9}$ & $\dfrac{689}{24}$ & $\dfrac{1435}{36}$ \\
$13$ & $\dfrac{2167}{72}$ & $\dfrac{23339}{480}$ & $\dfrac{48347}{720}$ \\
$14$ & $\dfrac{4711}{96}$ & $\dfrac{113099}{1440}$ & $\dfrac{155533}{1440}$ \\
$15$ & $\dfrac{609}{8}$ & $\dfrac{43547}{360}$ & $\dfrac{59689}{360}$ \\
$16$ & $\dfrac{685}{6}$ & $\dfrac{8116}{45}$ & $\dfrac{22189}{90}$ \\
$17$ & $\dfrac{331}{2}$ & $\dfrac{93677}{360}$ & $\dfrac{63887}{180}$ \\
$18$ & $\dfrac{22475}{96}$ & $\dfrac{58661}{160}$ & $\dfrac{239591}{480}$ \\
$19$ & $\dfrac{3877}{12}$ & $\dfrac{80683}{160}$ & $\dfrac{164509}{240}$ \\
$20$ & $\dfrac{15755}{36}$ & $\dfrac{49039}{72}$ & $\dfrac{8321}{9}$ \\
$21$ & $\dfrac{41885}{72}$ & $\dfrac{260095}{288}$ & $\dfrac{58775}{48}$ \\
$22$ & $\dfrac{219461}{288}$ & $\dfrac{339955}{288}$ & $\dfrac{51161}{32}$ \\
$23$ & $\dfrac{70807}{72}$ & $\dfrac{1094731}{720}$ & $\dfrac{92587}{45}$ \\
$24$ & $\dfrac{45151}{36}$ & $\dfrac{58073}{30}$ & $\dfrac{471121}{180}$ \\
$25$ & $\dfrac{56893}{36}$ & $\dfrac{584513}{240}$ & $\dfrac{1184609}{360}$ \\
$26$ & $\dfrac{567905}{288}$ & $\dfrac{4369937}{1440}$ & $\dfrac{1966783}{480}$ \\
$27$ & $\dfrac{43849}{18}$ & $\dfrac{5391893}{1440}$ & $\dfrac{3637933}{720}$ \\
$28$ & $\dfrac{53725}{18}$ & $\dfrac{1649711}{360}$ & $\dfrac{1112461}{180}$ \\
$29$ & $\dfrac{261107}{72}$ & $\dfrac{8009477}{1440}$ & $\dfrac{599823}{80}$ \\
$30$ & $\dfrac{1260085}{288}$ & $\dfrac{643613}{96}$ & $\dfrac{2601593}{288}$ \\
\hline
\end{longtable}}

{\small\renewcommand{\arraystretch}{2.0}
\begin{longtable}{cccc}
\caption{$k=3,4$}\label{tab:k34} \\
\hline
$N$ & \shortstack{$k=3$\\$\langle \mathcal{O}_{h^{3}}\rangle_{2,1}$} & \shortstack{$k=3$\\$\langle (\mathcal{O}_{h^{2}})^2\rangle_{2,1}$} & \shortstack{$k=4$\\$\langle \mathcal{O}_{h^{2}}\rangle_{2,1}$} \\
\hline\endfirsthead
\hline
$N$ & \shortstack{$k=3$\\$\langle \mathcal{O}_{h^{3}}\rangle_{2,1}$} & \shortstack{$k=3$\\$\langle (\mathcal{O}_{h^{2}})^2\rangle_{2,1}$} & \shortstack{$k=4$\\$\langle \mathcal{O}_{h^{2}}\rangle_{2,1}$} \\
\hline\endhead
$3$ & $0$ & $0$ & $0$ \\
$4$ & $0$ & $0$ & $0$ \\
$5$ & $0$ & $0$ & $\dfrac{7}{18}$ \\
$6$ & $\dfrac{43}{128}$ & $\dfrac{5}{8}$ & $\dfrac{479}{36}$ \\
$7$ & $\dfrac{19}{128}$ & $\dfrac{43}{128}$ & $\dfrac{100}{3}$ \\
$8$ & $\dfrac{4397}{640}$ & $\dfrac{3423}{320}$ & $\dfrac{35522}{45}$ \\
$9$ & $\dfrac{333}{160}$ & $\dfrac{171}{40}$ & $\dfrac{40157}{9}$ \\
$10$ & $\dfrac{891}{16}$ & $\dfrac{5559}{64}$ & $\dfrac{610369}{12}$ \\
$11$ & $\dfrac{1925}{128}$ & $\dfrac{5711}{128}$ & $\dfrac{824333}{2}$ \\
$12$ & $\dfrac{26819}{64}$ & $\dfrac{2809}{4}$ & $\dfrac{34946366}{9}$ \\
$13$ & $\dfrac{4103}{10}$ & $\dfrac{19743}{20}$ & $\dfrac{342850401}{10}$ \\
$14$ & $\dfrac{2615797}{640}$ & $\dfrac{1197049}{160}$ & $\dfrac{11195336303}{36}$ \\
$15$ & $\dfrac{1197055}{128}$ & $\dfrac{2548571}{128}$ & $\dfrac{25110973211}{9}$ \\
$16$ & $\dfrac{6677383}{128}$ & $\dfrac{6451649}{64}$ & $\dfrac{75425594740}{3}$ \\
$17$ & $\dfrac{5487451}{32}$ & $\dfrac{5602659}{16}$ & $\dfrac{2035518327202}{9}$ \\
$18$ & $\dfrac{245644191}{320}$ & $\dfrac{485531973}{320}$ & $\dfrac{366460548521263}{180}$ \\
$19$ & $\dfrac{1841966037}{640}$ & $\dfrac{3708890571}{640}$ & $\dfrac{109930488593513}{6}$ \\
$20$ & $\dfrac{382080383}{32}$ & $\dfrac{761254499}{32}$ & $\dfrac{494700228577868}{3}$ \\
$21$ & $\dfrac{748597415}{16}$ & $\dfrac{1500396715}{16}$ & $\dfrac{26713548871978087}{18}$ \\
$22$ & $\dfrac{24231218215}{128}$ & $\dfrac{6050591727}{16}$ & $\dfrac{53427293766298599}{4}$ \\
$23$ & $\dfrac{481546900087}{640}$ & $\dfrac{963729261271}{640}$ & $\dfrac{5409506153607089242}{45}$ \\
$24$ & $\dfrac{1932966905897}{640}$ & $\dfrac{1932263823803}{320}$ & $\dfrac{9737115937368659078}{9}$ \\
$25$ & $\dfrac{385847334445}{32}$ & $\dfrac{96481081787}{4}$ & $\dfrac{29211342472422043717}{3}$ \\
$26$ & $\dfrac{1545020581417}{32}$ & $\dfrac{6179408461275}{64}$ & $\dfrac{3154825197281537022883}{36}$ \\
$27$ & $\dfrac{24706099744317}{128}$ & $\dfrac{49415131677807}{128}$ & $\dfrac{14196713044138425153169}{18}$ \\
$28$ & $\dfrac{247138239531141}{320}$ & $\dfrac{123565142395647}{80}$ & $\dfrac{106475348763684501136574}{15}$ \\
$29$ & $\dfrac{123548215420867}{40}$ & $\dfrac{247100730447091}{40}$ & $\dfrac{383311254338224001103875}{6}$ \\
$30$ & $\dfrac{1581561511429645}{128}$ & $\dfrac{790773338621471}{32}$ & $\dfrac{20698807757780723786053103}{36}$ \\
\hline
\end{longtable}}

{\small\renewcommand{\arraystretch}{2.0}
\begin{longtable}{cc}
\caption{$k=5$}\label{tab:k5} \\
\hline
$N$ & $\langle \mathcal{O}_{h}\rangle_{2,1}$ \\
\hline\endfirsthead
\hline
$N$ & $\langle \mathcal{O}_{h}\rangle_{2,1}$ \\
\hline\endhead
$3$ & $0$ \\
$4$ & $0$ \\
$5$ & $\dfrac{575}{48}$ \\
$6$ & $\dfrac{446425}{1152}$ \\
$7$ & $\dfrac{1190875}{288}$ \\
$8$ & $\dfrac{95215265}{1152}$ \\
$9$ & $\dfrac{58139615}{48}$ \\
$10$ & $\dfrac{1281067475}{64}$ \\
$11$ & $\dfrac{182464698925}{576}$ \\
$12$ & $\dfrac{2929842376825}{576}$ \\
$13$ & $\dfrac{2926569910495}{36}$ \\
$14$ & $\dfrac{1498916779082335}{1152}$ \\
$15$ & $\dfrac{2997525491865275}{144}$ \\
$16$ & $\dfrac{383694910790346775}{1152}$ \\
$17$ & $\dfrac{47961439504640975}{9}$ \\
$18$ & $\dfrac{8185439876585296795}{96}$ \\
$19$ & $\dfrac{261933885505305016985}{192}$ \\
$20$ & $\dfrac{261933939418020078725}{12}$ \\
$21$ & $\dfrac{50291313461151029199775}{144}$ \\
$22$ & $\dfrac{6437288226849376029226325}{1152}$ \\
$23$ & $\dfrac{8583050930734623205146395}{96}$ \\
$24$ & $\dfrac{1647945780735323605618739485}{1152}$ \\
$25$ & $\dfrac{3295891560353304143456363375}{144}$ \\
$26$ & $\dfrac{210937059882166094762092392625}{576}$ \\
$27$ & $\dfrac{1124997652676478333241127361475}{192}$ \\
$28$ & $\dfrac{17999962442947015932850379703365}{192}$ \\
$29$ & $\dfrac{107999774657481861954789413532035}{72}$ \\
$30$ & $\dfrac{27647942312329181572772126241897275}{1152}$ \\
\hline
\end{longtable}}

In the $k\geq 2$ cases, we found that we had better consider the even $N$ case and the odd $N$ case
separately. If $k=2,3$, we have more than two pieces of data for the Gromov-Witten invariants for fixed $N$ and determine $A^{N,k,1}$ and $B^{N,k,1}$ explicitly for fixed $N$ with the data. Then we found the following result:
\ban
A^{N,2,1}&=&\frac{1}{48}(5N^5-50N^4+170N^3-217N^2+74N+9-(-1)^{N}9),\\
B^{N,2,1}&=&\frac{1}{8}(11N^2-17N+3-(-1)^{N}(5N^2-5N+3)),
\ean
and
\ban
A^{N,3,1}&=&\frac{1}{8\cdot 243}(40\cdot 4^N -(-1)^{N}320\cdot 2^N + 135N^5 - 1269N^4 + 3771N^3 - 3195N^2 - 522N + 280),
\\
B^{N,3,1}&=&\frac{1}{18}(20N(N - 1) - (-1)^{N}5\cdot2^{N}\cdot N(N - 1)).
\ean
Appearance of the factor $(-1)^N$ is the origin of our first observation of distinction between the $N$ even case and the $N$ odd case. If $k=4,5$, we have one piece of data for fixed $N$, but with the result of $k=2,3$ cases, we 
guessed the following formula, which agrees with all the data in the Tables.  
\ban
A^{N,4,1}&=&\frac{1}{3072}\Big(15\cdot 9^{N}-(-1)^{N}210\cdot 3^{N}+160N^5-1456N^4+3992N^3-2984N^2-672N+195\Big),\\
B^{N,4,1}&=&\frac{5}{32}\,N(N-1)\big(9-(-1)^{N}3^{N}\big),
\ean
and 
\ban
A^{N,5,1}&=&\frac{1}{75000}\Big(120\cdot 16^{N}-(-1)^{N} 2304\cdot 4^{N}+3125N^5-27875N^4+72425N^3-53725N^2-7270N\\
&&+2184\Big),\\
B^{N,5,1}&=&\frac{1}{10}\,N(N-1)\big(16-(-1)^{N}4^{N}\big).
\ean
We also used AI Claude in this process. By unifying these results as polynomials in $k$, we obtain the 
formula in Conjecture \ref{g=2}.

Lastly, we present some numerical data for $A^{N,k,1}$ and $B^{N,k,1}$.

\begin{table}[H]
\begin{tabular}{|c|c|c|}
\hline
{\bf Manifold} & $A^{*}$ & $B^{*}$\\
\hline
$M_{2}^{1}$&$0$&$0$ \\
\hline
$M_{2}^{2}$&${0}\;$&${0}$\; \\
\hline
$M_{2}^{3}$&${0}\;$&${0}$\; \\
\hline
$M_{2}^{4}$&${0}$\;&${0}$\; \\
\hline
$M_{2}^{5}$&${0}$\;&${0}$\; \\
\hline
$M_{3}^{1}$&$0$&$2$ \\
\hline
$M_{3}^{2}$&${7/8}\;$&${21/2}$\; \\
\hline
$M_{3}^{3}$&${96/27}\;$&${60/3}$\; \\
\hline
$M_{3}^{4}$&${347/64}$\;&${135/4}$\; \\
\hline
$M_{3}^{5}$&${988/125}$\;&${48}$\; \\
\hline
$M_{4}^{1}$&$0$&$6$ \\
\hline
$M_{4}^{2}$&${4/8}\;$&${12/2}$\; \\
\hline
$M_{4}^{3}$&${96/27}\;$&${-120/3}$\; \\
\hline
$M_{4}^{4}$&${405/16}$\;&${-135}$\; \\
\hline
$M_{4}^{5}$&${11812/125}$\;&${-288}$\; \\
\hline
$M_{5}^{1}$&$16$&$12$ \\
\hline
$M_{5}^{2}$&${98/8}$&${74/2}$ \\
\hline
$M_{5}^{3}$&${960/27}$&${600/3}$ \\
\hline
$M_{5}^{4}$&${9875/32}$\;&${1575/2}$\; \\
\hline
$M_{5}^{5}$&${42736/25}$\;&${2080}$\; \\
\hline
\end{tabular}
\end{table}

\begin{table}[H]
\begin{tabular}{|c|c|c|}
\hline
{\bf Manifold} & $A^{*}$ & $B^{*}$\\
\hline
$M_{2}^{2}$&${0}\;$&${0}$\; \\
\hline
$M_{3}^{2}$&${7/8}\;$&${21/2}$\; \\
\hline
$M_{4}^{2}$&${4/8}\;$&${12/2}$\; \\
\hline
$M_{5}^{2}$&${98/8}$&${74/2}$ \\
\hline
$M_{6}^{2}$&${143/2=572/8}$&${18=36/2}$ \\
\hline
$M_{7}^{2}$&${2033/8}$&${159/2}$ \\
\hline
$M_{8}^{2}$&${683=5464/8}$&${36=72/2}$ \\
\hline
$M_{9}^{2}$&${3093/2=12372/8}$&${138=276/2}$ \\
\hline
$M_{10}^{2}$&${3105=24840/8}$&${60=120/2}$ \\
\hline
$M_{11}^{2}$&${45675/8}$&${425/2}$ \\
\hline
$M_{12}^{2}$&${19615/2=78460/8}$&${90=180/2}$ \\
\hline
\end{tabular}
\end{table}

\begin{table}[H]
\begin{tabular}{|c|c|c|}
\hline
{\bf Manifold} & $A^{*}$ & $B^{*}$\\
\hline
$M_{2}^{3}$&${0}\;$&${0}$\; \\
\hline
$M_{3}^{3}$&${96/27}\;$&${60/3}$\; \\
\hline
$M_{4}^{3}$&${96/27}\;$&${-120/3}$\; \\
\hline
$M_{5}^{3}$&${960/27}$&${600/3}$ \\
\hline
$M_{6}^{3}$&${1135/9}$&${-500}$ \\
\hline
$M_{7}^{3}$&${4870/9}$&${1540}$ \\
\hline
$M_{8}^{3}$&${16147/9}$&${-3920}$ \\
\hline
$M_{9}^{3}$&${19724/3}$&${10320}$ \\
\hline
$M_{10}^{3}$&${70790/3}$&${-25500}$ \\
\hline
$M_{11}^{3}$&${271940/3}$&${62700}$ \\
\hline
$M_{12}^{3}$&${3162530/9}$&${-150040}$ \\
\hline
$M_{13}^{3}$&${12539792/9}$&${355160}$ \\
\hline
$M_{14}^{3}$&${49841417/9}$&${-828100}$ \\
\hline
\end{tabular}
\end{table}

\newpage

\section*{Funding} 
Our research is partially supported by JSPS Grant No. 22K03289. The research of M. J. is also partially supported by JSPS Grant No. 24H00182.

\section*{Disclosure Statements on Competing Interests} 
We have no relevant financial or non-financial competing interests to declare.

\section*{Data Availability Statement}
All data generated or analyzed during this study are included in this article.

\end{document}